\documentclass[final,3p,times]{elsarticle}
\usepackage{amsmath,amssymb,amsthm}
\usepackage[hidelinks]{hyperref}
\journal{Applied Mathematics Letters}
\newtheorem{theorem}{Theorem}
\newtheorem{lemma}[theorem]{Lemma}
\DeclareMathOperator{\sn}{sn}
\DeclareMathOperator{\cn}{cn}
\DeclareMathOperator{\am}{am}

\begin{document}
\begin{frontmatter}

\title{Lam\'e spectral gaps and two stability conjectures for the
Woinowsky--Krieger beam}

\author{Lin Lu}

\author{Zhigang Wang\corref{mycorrespondingauthor}}
\cortext[mycorrespondingauthor]{Corresponding author.}
\ead{wangmath@163.com}
\address{School of Mathematics and Statistics and Hunan Provincial University Key Laboratory for Big Data Analysis and Application, 
 \\ Hunan First Normal University,
Changsha, 410205,  P R China}

\begin{abstract}
At critical compression, arbitrarily small oscillations of a nonlinear
Woinowsky--Krieger beam mode can be exponentially unstable to
perturbations in a higher mode. We prove that stability holds throughout
a neighborhood of zero positive energy exactly when the squared ratio
of the mode numbers is a triangular number. For every other ratio,
infinitely many open intervals of exponential instability accumulate at
zero energy. This classification disproves Conjecture~10 of Battisti et al.
  [Battisti, Berchio, Ferrero and Gazzola, J. Math. Pures Appl. 108
(2017), 885–917]. At subcritical compression, we prove
their Conjecture~11 by showing that every mode pair in their high-energy
stability range has an open interval of intermediate-energy exponential
instability. Both results follow from an exact Lam\'e reduction and the
position of the energy-dependent spectral parameter relative to the
band edges.
\end{abstract}


\end{frontmatter}

\section{Introduction and main results}

The extensible beam model of Woinowsky-Krieger \cite{WK} accounts
for the change in axial force induced by transverse deflection. Dickey
\cite{Dickey} studied free vibrations and dynamic buckling for a
hinged extensible beam. In the normalization of \cite{BBFG}, the
unforced equation on $(0,\pi)$ is
\begin{equation}
 u_{tt}+u_{xxxx}
 +\left(P-\frac{2}{\pi}\int_0^\pi u_x^2\,\mathrm dx\right)u_{xx}=0,
 \qquad
 u=u_{xx}=0\quad\text{at }x=0,\pi,
 \label{beam}
\end{equation}
where $P$ is the axial compression. The nonlocal term couples the
sine modes through the common axial force. A solution initially
confined to one mode remains in that mode, but its stability under
perturbations in a second mode depends on its energy.

The instability of single-mode periodic motions at large energy has
been studied for the nonlinear string by Cazenave and Weissler
\cite{CW} and for classes of Kirchhoff equations by Ghisi and Gobbino
\cite{GhisiGobbino}. In related second-order Hamiltonian systems,
Berchio, Gazzola and Zanini \cite{BGZ} used Mathieu equations to
explain how energy can pass from a dominant mode to another mode.
For the beam \eqref{beam}, Battisti et al.
\cite{BBFG} derived the transverse Hill equation and obtained
stability criteria at small and large energies. The two conjectures
studied here concern the low-energy limit when the linear restoring
term vanishes and the possible loss of stability at intermediate
energies.

Let $m,n$ be positive integers with $m<n$, and suppose $0\le P\le m^2$.
A pure $m$-th mode of \eqref{beam} has the form
$u(x,t)=\Theta_m(t)\sin(mx)$. Its time component and conserved
modal energy satisfy
\begin{gather}
 \ddot\Theta_m+m^2(m^2-P)\Theta_m+m^4\Theta_m^3=0,
 \label{duffing}\\
 E=\tfrac12\dot\Theta_m^2+\tfrac12 m^2(m^2-P)\Theta_m^2
       +\tfrac14m^4\Theta_m^4.
 \label{energy}
\end{gather}
Its linear stability with respect to the $n$-th mode means that every
solution of the transverse variational equation
\begin{equation}
 \ddot\xi+\bigl[n^2(n^2-P)+m^2n^2\Theta_m(t)^2\bigr]\xi=0
 \label{hill}
\end{equation}
is bounded on $\mathbb R$, as in \cite[Definition~2]{BBFG}.
We call the mode exponentially unstable with respect to the $n$-th
mode if \eqref{hill} has an exponentially growing solution. Put
\[
 r=\frac{n^2}{m^2},\qquad
 I_S=\bigcup_{k\ge0}
 \bigl(k(2k+1),(k+1)(2k+1)\bigr).
\]
For $r\in I_S$, Theorems~8 and~9 of \cite{BBFG}
guarantee stability at sufficiently large energies.
 Since $r>1$, membership in $I_S$ implies
$r>3$. Each interval defining $I_S$ lies between consecutive triangular
numbers and is open.

At critical compression, $P=m^2$, the restoring force of the main
mode is purely cubic, and its period diverges as the energy tends to
zero. Conjecture~10 of \cite{BBFG} predicts stability at all
sufficiently small positive energies. Theorem~\ref{thm:critical}
classifies exactly which mode pairs have such a stable interval.
At subcritical compression, $0\le P<m^2$, the stability results of
\cite[Theorem~8]{BBFG} cover both small and large energies when
$r\in I_S$. Numerical computations for $P=0$ led the authors to
conjecture an intervening interval of instability
\cite[Conjecture~11]{BBFG}. Theorem~\ref{thm:subcritical} proves this
for every subcritical compression and every mode pair with $r\in I_S$.

\begin{theorem}[Critical compression]\label{thm:critical}
Suppose $P=m^2$. There exists $E_1>0$ such that
\eqref{hill} is stable for every $0<E<E_1$ if and only if
$r=\ell(\ell+1)/2$ for an integer $\ell\ge 1$.
For every other $r$, there are infinitely many disjoint open energy
intervals of exponential instability accumulating at $E=0$.
In particular, $(P,m,n)=(1,1,2)$ is a counterexample to
Conjecture~10 of \cite{BBFG}, with $r=4\in I_S$.
\end{theorem}

\begin{theorem}[Subcritical compression]\label{thm:subcritical}
Suppose $0\le P<m^2<n^2$ and $r\in I_S$. Let $E_1,E_2$ be
thresholds as in \cite[Theorem~8]{BBFG}. There exist
$E_1<E_3<E_4<E_2$ such that \eqref{hill} has an exponentially
growing solution for every $E\in(E_3,E_4)$.
For $0<E<E_1$ and $E>E_2$ the equation is stable.
\end{theorem}

Both results come from writing the transverse Hill equation as a
Lam\'e spectral problem. At critical compression, the Jacobi parameter
is fixed and decreasing the energy sends the spectral parameter
through the high-energy part of a single spectrum. At subcritical
compression, the potential and the spectral parameter both vary with
energy. Comparing their values at the two ends of the parameter range
forces the spectral parameter through an open gap.

\section{Reduction to a Lam\'e equation}

Write $d=m^2-P$. Take the origin of time at the positive turning
point $A$ of the orbit of energy $E>0$. Since $d\ge0$, the potential
in \eqref{energy} is even and strictly increasing on the positive
axis, and this turning point is unique. All initial data of energy
$E$ are time translates of this orbit. Set
\begin{equation}
 X=m^2A^2,\qquad \omega^2=m^2(d+X),\qquad
 p=\frac{X}{2(d+X)},\qquad E=\frac{dX}{2}+\frac{X^2}{4}.
 \label{parameters}
\end{equation}
The Jacobi parameter $p$ is the square of the elliptic modulus.
Using $\cn''=(2p-1)\cn-2p\cn^3$ and the initial conditions
$\Theta_m(0)=A$ and $\dot\Theta_m(0)=0$ gives
\[
 \Theta_m(t)=A\cn(\omega t\mid p).
\]
With $s=\omega t$ and $\xi(t)=y(\omega t)$, use
$\cn^2=1-\sn^2$ to transform \eqref{hill} into
\begin{equation}
 L_p y=h y,\qquad
 L_p=-\frac{\mathrm d^2}{\mathrm ds^2}+2rp\,\sn^2(s\mid p),
 \qquad
 h=r\,\frac{n^2-P+X}{d+X}.
 \label{lame}
\end{equation}
The potential has period $L(p)=2K(p)$, where
\[
 K(p)=\int_0^{\pi/2}(1-p\sin^2\phi)^{-1/2}\,\mathrm d\phi.
\]
Let $\nu>0$ be defined by $\nu(\nu+1)=2r$. Then \eqref{lame}
is the Lam\'e equation of degree $\nu$ in the convention of
\cite[Section~29.2]{DLMF}. Time translation and constant time rescaling
preserve boundedness and exponential growth.

\section{Band edges and open gaps}

For fixed $r$ and $p$, let $\lambda_0(p)$ be the lowest periodic
eigenvalue of $L_p$ on $[0,L(p)]$. Denote the consecutive pairs
of band edges by $\lambda_j^-(p)\le\lambda_j^+(p)$ for $j\ge1$.
The pair corresponds to the boundary condition
\[
 (y,y')(L(p))=(-1)^j(y,y')(0).
\]
With eigenvalues numbered from zero and counted with multiplicity
in each boundary problem, the indices of the pair are $j-1,j$.
In the usual ordering
\[
 \lambda_0(p)<\lambda_1^-(p)\le\lambda_1^+(p)
   <\lambda_2^-(p)\le\lambda_2^+(p)<\cdots,
\]
the $j$-th gap is the interval
$(\lambda_j^-(p),\lambda_j^+(p))$.
By Floquet theory, the monodromy matrix over $L(p)$ has determinant
one. Its trace has absolute value greater than two in an open gap,
so one multiplier has modulus greater than one. Inside a band the multipliers are distinct
and unimodular. At a simple band edge the repeated multiplier $\pm1$
has a nontrivial Jordan block, and a solution can grow linearly. At a
closed gap, two independent solutions have the same boundary sign, so
the monodromy is $\pm I$ and all solutions are bounded
\cite[Section~29.9]{DLMF}\cite[Section~2]{HHV}.

The edges are continuous on $0\le p\le1/2$. Indeed, upon setting
$s=L(p)x$, the operators with the same boundary sign on $[0,1]$
are unitarily equivalent to
$-L(p)^{-2}\mathrm d^2/\mathrm dx^2+V_p(L(p)x)$, where
$V_p(s)=2rp\,\sn^2(s\mid p)$. The rescaled potential depends
continuously on $p$ in the uniform norm. Multiplication of the
operator by $L(p)^2$ fixes the kinetic term, so continuity follows
from the min--max principle and continuity of $L(p)$. The same
principle and the bound $0\le V_p\le 2rp$ give
\begin{equation}
 \left(\frac{j\pi}{L(p)}\right)^2
 \le \lambda_j^-(p)\le\lambda_j^+(p)
 \le \left(\frac{j\pi}{L(p)}\right)^2+2rp .
 \label{bounds}
\end{equation}
Here the free eigenvalues in the boundary problem with sign $(-1)^j$
are obtained from the Fourier modes $e^{ia\pi s/L(p)}$ with
$a\equiv j\pmod{2}$. In particular,
\begin{equation}
 \lambda_j^-(0)=\lambda_j^+(0)=j^2,\qquad
 \lambda_j^-(1/2)\ge j^2/2.
 \label{endpoint-bounds}
\end{equation}
The integral formula for $K(p)$ gives
$\pi\le L(p)\le\sqrt{2}\pi$ for $0\le p\le 1/2$, which yields the
last inequality.

\begin{lemma}[Lam\'e gap opening]\label{lemma:open}
If $\nu\notin\mathbb Z$, then every gap is open for
$0<p\le 1/2$.
\end{lemma}

\begin{proof}
We include a Fourier proof of the classical noncoexistence property
\cite[Sections~29.3(ii) and~29.9]{DLMF}. Let
$S=\nu(\nu+1)$, $x=\am(s\mid p)$, and $Y(x)=y(s)$.
The amplitude variable satisfies
$x'(s)=\sqrt{1-p\sin^2 x}$ and $x(s+L(p))=x(s)+\pi$. The
equation in this variable is
\[
 (1+a\cos 2x)Y''-a\sin 2x\,Y'
   +(b+aS\cos 2x)Y=0,
 \qquad a=\frac{p}{2-p},\quad b=\frac{2h-pS}{2-p}.
\]
If $y$ is periodic or antiperiodic over $L(p)$, then $Y$ is smooth
and $2\pi$-periodic and its Fourier coefficients have even or odd
indices, respectively. For one fixed parity, the coefficients $c_j$
satisfy
\begin{equation}
 \alpha_j c_{j-2}+(b-j^2)c_j+\gamma_j c_{j+2}=0,\qquad
 \begin{cases}
 \alpha_j=\tfrac a2[S-(j-2)(j-1)],\\
 \gamma_j=\tfrac a2[S-(j+2)(j+1)] .
 \end{cases}
 \label{recurrence}
\end{equation}
Both off-diagonal coefficients are nonzero since $S=t(t+1)$ for
integer $t$ would imply integer $\nu$.

Let $c_j$ and $\widetilde c_j$ be the coefficients of two solutions
having the same boundary sign. The determinants
$D_j=c_j\widetilde c_{j+2}-\widetilde c_jc_{j+2}$ satisfy
$D_j=(\alpha_j/\gamma_j)D_{j-2}$. If one $D_j$ were nonzero,
all would be nonzero in that parity. For large positive $j$,
$\alpha_j/\gamma_j=1+O(j^{-1})>0$, so the logarithms of the
successive ratios are bounded below by $-C/j$ for a constant $C$.
Summing along the parity class gives a polynomial lower bound
$|D_j|\ge c j^{-C'}$ for some $c,C'>0$. The Fourier coefficients
of smooth functions decay faster than any power, which contradicts
this bound. Thus all $D_j$ vanish. Choose a pair of consecutive
coefficients (in that parity class) of a nonzero solution for which
at least one entry is nonzero. The corresponding pair of the other
solution is proportional to it. The recurrence \eqref{recurrence}
propagates this proportionality in both directions, so the two
solutions are dependent. A closed gap would give two independent
solutions with the same boundary sign, proving the claim.
\end{proof}

\section{Critical compression}

Suppose $P=m^2$. Then $d=0$, $X=2\sqrt E$, and
\eqref{parameters}--\eqref{lame} give
\begin{equation}
 p=\frac12,\qquad h(E)=r+\frac{B}{\sqrt E},
 \qquad B=\frac{r(n^2-m^2)}{2}>0.
 \label{critical-path}
\end{equation}
The operator $L_{1/2}$ is fixed and $h(E)$ is strictly decreasing
from $+\infty$ to $r$ as $E$ runs from zero to infinity.

If $\nu\notin\mathbb Z$, Lemma~\ref{lemma:open} and
\eqref{endpoint-bounds} show that
$r<\lambda_j^-(1/2)<\lambda_j^+(1/2)$ for all sufficiently large
$j$. Every energy in the nonempty interval
\begin{equation}
 \left(
 \frac{B^2}{(\lambda_j^+(1/2)-r)^2},
 \frac{B^2}{(\lambda_j^-(1/2)-r)^2}
 \right)
 \label{critical-energy-gaps}
\end{equation}
gives $h(E)$ in the $j$-th open gap and hence exponential
instability. These intervals are disjoint and their endpoints tend
to zero by \eqref{endpoint-bounds}. For $m=1,n=2$, one has $r=4$,
$\nu=(\sqrt{33}-1)/2$ and $B=6$, so already all $j\ge3$ give
intervals of the form \eqref{critical-energy-gaps}.

If $\nu=\ell$ is an integer, precisely the first $\ell$ gaps are
open \cite[Theorem~2.1]{HHV}. For every $h>\lambda_\ell^+(1/2)$,
the spectral parameter is in a band interior or at a closed gap,
and all solutions are bounded. By \eqref{bounds},
$\lambda_\ell^+(1/2)\le \ell^2+r$, so \eqref{critical-path}
guarantees stability for $0<E<B^2/\ell^4$. Since
$\nu(\nu+1)=2r$, the integer-degree condition is equivalent to
$r=\ell(\ell+1)/2$. This proves Theorem~\ref{thm:critical}.

\section{Subcritical compression}

For $d>0$, \eqref{parameters} gives $X=2dp/(1-2p)$ and
\[
 E(p)=d^2\frac{p(1-p)}{(1-2p)^2}.
\]
Thus $p\mapsto E(p)$ is a strictly increasing continuous bijection
from $(0,1/2)$ onto $(0,\infty)$. The spectral parameter is given by
\begin{equation}
 h(p)=r\bigl[(1-2p)\kappa+2p\bigr],
 \qquad \kappa=\frac{n^2-P}{m^2-P}
             =r+\frac{(r-1)P}{m^2-P}\ge r .
 \label{subcritical-path}
\end{equation}
At the endpoints, $h(0)=r\kappa\ge r^2$ and $h(1/2)=r$.

For $r\in I_S$ we have $r>3$ and $\nu\notin\mathbb Z$, by the
description of $I_S$ in Section~1. Choose $j=\lceil r\rceil-1$, so
$j\ge3$ and $j<r\le j+1$. At $p=0$ we have
\[
 h(0)\ge r^2>j^2=\lambda_j^+(0),
\]
whereas at $p=1/2$ we have
\[
 h(1/2)=r\le j+1< j^2/2\le\lambda_j^-(1/2).
\]
The function
$p\mapsto h(p)-\tfrac12(\lambda_j^-(p)+\lambda_j^+(p))$
is continuous and has opposite signs at the two endpoints.
It therefore vanishes at some $p_*\in(0,1/2)$. By
Lemma~\ref{lemma:open}, at $p_*$ the value $h(p_*)$ lies strictly
between $\lambda_j^-(p_*)$ and $\lambda_j^+(p_*)$. Both inequalities
persist on an open neighborhood of $p_*$, whose image under
$E(p)$ is an open interval of exponential instability.

By \cite[Theorem~8(i), (iii)]{BBFG}, all solutions are bounded
for $0<E<E_1$ and $E>E_2$. The open interval of exponential
instability thus lies inside $(E_1,E_2)$. Choosing two interior
points $E_3<E_4$ gives Theorem~\ref{thm:subcritical} and proves
Conjecture~11 of \cite{BBFG}.
\\
\\
{\bf Acknowledgements}
\vskip3mm
This work is supported by the Key Project of Education Department of Hunan Province (No.25A0668) and by
the National Natural Science Foundation of China (No.12571172, No.12471158, No.12475049)
 and by the Natural Science Foundation of Hunan Province (No.2026JJ81121).

\section*{Competing interests}
The authors declare that they have no conflict of interests.

\section*{Authors' contributions}
All authors contributed equally to writing of this paper. All authors read and approved the final manuscript.

\section*{Data availability}
No data was used for the research described in the article.

\section*{Declaration of generative AI use}

During the preparation of this work, the authors used
AI to assist with language editing, manuscript
organization and mathematical
verification. The authors reviewed, revised and edited the
resulting content and take full responsibility for
the content of the published article.


\begin{thebibliography}{99}
\bibitem{WK}
S.~Woinowsky-Krieger,
\textit{The effect of an axial force on the vibration of hinged bars},
J. Appl. Mech. \textbf{17} (1950), 35--36.
\url{https://doi.org/10.1115/1.4010053}.

\bibitem{Dickey}
R.~W. Dickey,
\textit{Free vibrations and dynamic buckling of the extensible beam},
J. Math. Anal. Appl. \textbf{29} (1970), 443--454.
\url{https://doi.org/10.1016/0022-247X(70)90094-6}.

\bibitem{BBFG}
U.~Battisti, E.~Berchio, A.~Ferrero, and F.~Gazzola,
\textit{Energy transfer between modes in a nonlinear beam equation},
J. Math. Pures Appl. \textbf{108} (2017), 885--917.
\url{https://doi.org/10.1016/j.matpur.2017.05.010}.

\bibitem{CW}
T.~Cazenave and F.~B. Weissler,
\textit{Unstable simple modes of the nonlinear string},
Quart. Appl. Math. \textbf{54} (1996), 287--305.

\bibitem{GhisiGobbino}
M.~Ghisi and M.~Gobbino,
\textit{Unstable simple modes for a class of Kirchhoff equations},
Ann. Fac. Sci. Toulouse Math. (6) \textbf{10} (2001), 639--658.
\url{https://doi.org/10.5802/afst.1006}.

\bibitem{BGZ}
E.~Berchio, F.~Gazzola, and C.~Zanini,
\textit{Which residual mode captures the energy of the dominating mode
in second order Hamiltonian systems?}
SIAM J. Appl. Dyn. Syst. \textbf{15} (2016), 338--355.
\url{https://doi.org/10.1137/140990577}.


\bibitem{DLMF}
H.~Volkmer, \textit{Lam\'e functions}, Chapter~29 in
NIST Digital Library of Mathematical Functions.
\url{https://dlmf.nist.gov/29}.

\bibitem{HHV}
W.~A. Haese-Hill, M.~A. Halln\"as, and A.~P. Veselov,
\textit{On the spectra of real and complex Lam\'e operators},
SIGMA \textbf{13} (2017), 049, 23 pp.
\url{https://doi.org/10.3842/SIGMA.2017.049}.
\end{thebibliography}
\end{document}